\documentclass[reqno,11pt]{amsart}
\usepackage{pstricks,pst-plot,}
\usepackage{color}
\usepackage{hyperref, cleveref, comment}
\usepackage{cancel}
\usepackage{tikz}
\usepackage{float}
\usepackage{enumitem}
\usepackage{cancel}
\usepackage{comment}

\usepackage[colorinlistoftodos]{todonotes}

\definecolor{Black}{cmyk}{0,0,0,1}
\definecolor{OrangeRed}{cmyk}{0,0.6,1,0} % half magenta only, full yellow
\definecolor{DarkBlue}{cmyk}{1,1,0,0.20}
\definecolor{myblue}{rgb}{0.66,0.78,1.00}
\definecolor{Violet}{cmyk}{0.79,0.88,0,0}
\definecolor{Lavender}{cmyk}{0,0.48,0,0}

\newcommand\spiral{}% Just for safety so \def won't overwrite something
\def\spiral[#1](#2)(#3:#4:#5){% \spiral[draw options](placement)(end angle:revolutions:final radius)
	\pgfmathsetmacro{\domain}{pi*#3/180+#4*2*pi}
	\draw [#1,shift={(#2)}, domain=0:\domain,variable=\t,smooth,samples=int(\domain/0.08)] plot ({\t r}: {#5*\t/\domain})
}
\parskip=\smallskipamount

\newtheorem{theorem}{Theorem}[section]
\newtheorem{lemma}[theorem]{Lemma}

\theoremstyle{definition}

\newtheorem{remark}[theorem]{Remark}

\newcommand{\cG}{\mathcal{G}}

\newcommand{\cS}{\mathcal{S}}

\newcommand{\C}{\mathbb{C}}

\newcommand{\bea}{\begin{eqnarray*}}
\newcommand{\eea}{\end{eqnarray*}}

\numberwithin{equation}{section}

\begin{document}
\title{Notes on dynamics of a semigroup of  shift-like maps} 
\author{Ramanpreet Kaur and Ratna Pal}

\address{RK: Institute of Mathematics and Applications, Bhubaneswar, Odisha, 751029.}
\email{preetmaan444@gmail.com, ramanpreet.ima@iomaorissa.ac.in}
\address{RP: Theoretical Statistics and Mathematics Unit,
Indian Statistical Institute, Bangalore Centre, 8th Mile Mysore Road, Bangalore, 560059.}
\email{ratna.math@gmail.com, ratna@isibang.ac.in}

\maketitle

\begin{abstract}
In this note, we establish the existence of dynamical Green's functions associated with finitely generated semigroups of shift-like polynomial automorphisms of type $\nu$ of \(\mathbb{C}^N\).
\end{abstract}

\section{Introduction}
\noindent 
The aim of this article is to study certain aspects of the dynamics of semigroups of polynomial automorphisms of $\C^N$, for $N\geq 2$, generated by finitely many shift-like maps each of type $\nu$. In particular, we develop a potential-theoretic approach to their dynamics by constructing the associated positive and negative dynamical Green's functions. Recall from \cite{Bedford1998} that for $1\leq\nu\leq N-1$, a polynomial automorphism $F$ of $\C^N$ is called a $\nu$-shift-like map if it is of the form
\begin{equation}\label{shift-like map}
F(x_1,x_2,\ldots,x_N)=(x_2,x_3,\ldots,x_N,p(x_{N-\nu+1})-ax_1),
\end{equation}
where $a\in\C^*$ and $p$ is a polynomial of degree $d\geq2$. The degree of $F$ is defined to be $d$. These maps are natural higher-dimensional analogues of generalized H\'enon maps. Indeed, for $N=2$ and $\nu=1$, the above expression reduces to that of a generalized H\'enon map. By a classical result of Friedland and Milnor (\cite{FrieidlandMilnor}), every polynomial automorphism of $\C^2$ with dynamical degree greater than one is polynomially conjugate to a finite composition of generalized H\'enon maps. Although no comparable general classification is available in higher dimensions, shift-like maps constitute an important class for which several features of H\'enon dynamics persist. Their dynamics, however, exhibits additional complexities arising from the geometry at infinity and the dependence of the forward and backward growth rates on the type $\nu$.

%\medskip 
%\noindent 
While classical complex dynamics is concerned with the iteration of a single map, semigroup dynamics involves all possible compositions of maps from a prescribed collection. This framework is closely related to non-autonomous and random dynamical systems, but presents additional challenges arising from the interplay among the generating maps. For instance, a point may have a bounded orbit under one sequence of compositions of the generators while escaping to infinity under another. Moreover, in contrast to the dynamics of a single map, the Fatou and Julia sets of a semigroup need not be completely invariant under its elements. These phenomena necessitate new approaches to understanding boundedness and escape of orbits, as well as to constructing dynamically meaningful invariant objects.

%\medskip 
%\noindent 
The systematic study of rational semigroups on the Riemann sphere was initiated by Hinkkanen and Martin \cite{HinkkanenMartin1996}, motivated in part by their connection with Kleinian groups. Subsequent work of Sumi (\cite{Sumi2001ETDS}, \cite{Sumi2011PLMS},\cite{Sumi2011DCDS}) has considerably developed the theory of rational and polynomial semigroups, particularly the structure and connectedness of Julia sets and their relationship with random complex dynamics. An important direction in this theory concerns the construction of measures and potentials associated with semigroups. The classical equidistribution results of Brolin (\cite{Brolin}) for polynomials and Lyubich (\cite{Lyubich}) for rational maps were extended to finitely generated rational semigroups by Boyd (\cite{Byod}), who constructed a dynamically associated measure supported on the Julia set. For polynomial semigroups, this measure need not coincide with the classical logarithmic equilibrium measure of the Julia set. Londhe (\cite{Londhe2022}) subsequently investigated this phenomenon using logarithmic potential theory, interpreting the dynamical measure as an equilibrium measure in the presence of a suitable external field.

%\medskip 
%\noindent 
In the dynamics of polynomial automorphisms of $\C^2$, the counterparts of these measures and potentials are the dynamical Green's currents and functions (see  \cite{BSI 1991}, \cite{BSII 1991}, \cite{BSIII 1992}).  Bera (\cite{Bera}) extended this framework to finitely generated semigroups of H\'enon maps, establishing the existence of continuous plurisubharmonic positive and negative dynamical Green's functions and using them to investigate Julia sets, semi-invariant currents and equidistribution. The present work  may be viewed as a continuation of these developments in the setting of shift-like polynomial automorphisms. 

%\medskip 
%\noindent 
 Let $ \cG=\{F_i: 1\leq i\leq m_0\}$, where each $F_i$ is a shift-like maps of type $\nu$ on $\mathbb{C}^N$ as in (\ref{shift-like map}) with $\deg F_i=d_i \geq 2$, for $1\leq i\leq m_0$.  Let $\mathcal{S}=\langle  \cG \rangle $ be a semigroup under functional composition. Set $D=\sum_{j=1}^m d_j,$ and for $k\in\mathbb{N}$, let $\cG_k$ denote the collection of words of length $k$ in the generators. For $f=F_{i_1}\circ \cdots  \circ F_{i_k}$, with $F_{i_j}\in \cG$ for $1\leq j \leq k$, let
 \[
 f^{[\nu]}=F_{i_1}^{\nu} \circ \cdots  \circ F_{i_k}^\nu \text{ and }  f^{-[N-\nu]}=F_{i_1}^{-(N-\nu)} \circ \cdots  \circ F_{i_k}^{-(N-\nu)}.
 \]
In general, for $r\in\mathbb{N},$ let
\[f^{[r]}=F_{i_1}^{r} \circ \cdots  \circ F_{i_k}^r \text{ and }  f^{-[r]}=F_{i_1}^{-r} \circ \cdots  \circ F_{i_k}^{-r}.\]
We define
\[
G_k^+(x)=\frac{1}{D^k}\sum_{f\in\cG_k}\log^+ \left\lVert f^{[\nu]}(x)\right \rVert
\text{ and }
G_k^-(x)=\frac{1}{D^k}\sum_{f\in\cG_k}\log^+\left\lVert f^{-[N-\nu]}(x)\right\rVert,
\]
for $x\in \mathbb{C}^N$, where $\log^+(t)=\max\{\log t,0\}$ for $t \geq 0$.  Our main result is the following.
\begin{theorem}\label{main theorem}
Let $\mathcal{S}$ be a finitely generated semigroup as considered above. Then the sequences $\{G_k^\pm\}$ converge pointwise to continuous plurisubharmonic functions $G_{\mathcal{S}}^\pm$, respectively, on $\C^N$.
\end{theorem}
The limit functions will be referred to as the positive and negative dynamical Green's functions associated with $\cS$ with respect to the generating set $\cG$.   
Also, it can be easily seen that the limit functions $G_{\mathcal{S}}^{\pm}$ satisfy the following.
\[\sum\limits_{i=1}^{m_0}G_{\mathcal{S}}^+(F_i^{[\nu]}(x))=D G_{\mathcal{S}}^+(x) \text{ and } \sum\limits_{i=1}^{m_0}G_{\mathcal{S}}^-(F_i^{[N-\nu]}(x))=D^{-1} G_{\mathcal{S}}^-(x) \text{ for every } x\in\mathbb{C}^N.\]

\medskip 
\noindent
{\textbf{Acknowledgements:}}  
The first author is supported by the Institute Post-doctoral Fellowship
program at the Institute of Mathematics and Applications, Bhubaneswar, India. The second author is partially supported by the Mathematical Research Impact Centric Support
 (MTR/2023/001258) and the Advanced Research Grant (ARG/2025/007852) of the Anusandhan National Research Foundation (ANRF), India. 

\medskip 
\noindent
{\textbf{AI Declaration:}}  All mathematical statements and their proofs are the original work of the authors.

\section{Preparatory Lemmas}
\noindent 
In this section, we introduce several dynamically significant sets associated with semigroups of shift-like maps and establish some of their basic properties. We also prove a series of preparatory lemmas that will be instrumental in establishing the existence of the dynamical Green's functions, as stated in Theorem \ref{main theorem}. 

For $0<R<\infty, 1\leq j\leq N,$ and $1\leq \nu\leq N-1,$  we define 
\begin{align*}
V_R&:=\{x=(x_1,x_2,\dots,x_N)\in\mathbb{C}^N: \|x\|\leq R\},\\
V_j&:=\{x=(x_1,x_2,\dots,x_N)\in\mathbb{C}^N: |x_j|\geq R, |x_j|=\|x\|\},\\
V^-_R&:= \bigcup\limits_{j=1}^{N-\nu}V_j \quad \text{ and } \quad V^+_R= \bigcup\limits_{j=N-\nu+1}^{N}V_j \\
\end{align*}
Note that for $x=(x_1, x_2,\dots, x_N)\in\mathbb{C}^N$, the quantity $\|x\|$ denotes the max norm, i.e., $\|x\|=\max\{|x_i|: 1\leq i\leq N\}$.
The filtration sets $V_R$ and $V_R^\pm$ play a crucial role in localizing the dynamics of semigroups of shift-like maps. We now introduce the following dynamical sets, which are fundamental to our subsequent analysis.
\begin{align*}
\mathcal{U}_{ \cS}^+&=\{x\in\mathbb{C}^N: \|f_k^{[\nu]}(x)\|\to\infty \text{ as }k\to\infty, \text{ for some sequence } \{f_k\}\subset \cS\};\\
\mathcal{K}_{ \cS}^+&=\{x\in\mathbb{C}^N: \{f_k^{[\nu]}(x)\} \text{ is bounded for every sequence } \{f_k\}\subset \cS\};\\
\mathcal{U}_{ \cS}^-&=\{x\in\mathbb{C}^N: \|f_k^{-[N-\nu]}(x)\|\to\infty \text{ as }k\to\infty, \text{ for some sequence } \{f_k\}\subset \cS\};\\
\mathcal{K}_{ \cS}^-&=\{x\in\mathbb{C}^N: \{f_k^{-[N-\nu]}(x)\} \text{ is bounded for every sequence } \{f_k\}\subset \cS\};\\
\textbf{K}_{ \cS}^+&=\{x\in\mathbb{C}^N:\text{ there exist }f_k\in\cG_{n_k} \text{ such that  }n_k\to\infty \text{ and } \{f^{[\nu]}_k(x)\} \text{ is bounded}\};\\
\textbf{K}_{ \cS}^-&=\{x\in\mathbb{C}^N:\text{ there exist  } h_k\in\mathcal{G}_{n_k} \text{ such that }n_k\to\infty \text{ and  } \{h_k^{-[N-\nu]}(x)\} \text{ is bounded}\};\\
\textbf{U}_{ \cS}^{+}&=\mathbb{C}^N\setminus \textbf{K}_{\mathcal{S}}^+;\\
\textbf{U}_{\mathcal{S}}^-&=\mathbb{C}^N\setminus \textbf{K}_{\mathcal{S}}^+.&
\end{align*}
% {\color{red} 1. There are two notion of escaping sets as well. We are using this in the next lemma, \\
 %2. Please specify somewhere what $h^\nu$ is}.

\begin{lemma}\label{lemma0.1}(Existence of uniform filtration)
Let $\mathcal{S}$ be a semigroup generated by finitely many polynomial shift-like maps on $\mathbb{C}^N$ of  type $\nu$ as considered in the Introduction, where $1\leq \nu\leq N-1$. Then there exists a real number $R_{ \cS}>0$ such that for any $R\geq R_{ \cS}$, the following hold:
\begin{itemize}
\item[(1)] for any $f\in  \cS,$ we have 
\[{f(V^+_R)}\subset V^+_R \text{ and } {f^{-1}(V^-_R)}\subset V^-_R; \]
\item[(2)] for any  $f\in  \cS,$ we have  
\[{f^{[\nu]}(V^+_R)}\subset \mathsf{int}(V^+_R) \text{ and } {f^{-[N-\nu]}(V^-_R)}\subset \mathsf{int}(V^-_R);\]
\item[(3)] for any $r\in\mathbb{N}$ and for any sequence $\{f_k\}_{k\geq 1}\subset\mathcal{S}$, with $f_k\in\mathcal{G}_k$, there  exist  sequences of positive real numbers $\{R_k\}$ and  $\{R_k^{'}\}$, both tending to infinity, as $k\to\infty$, such that
\[V_{R_k}\cap f_k^{[r]}(V^+_R)=\emptyset \text{ and } V_{R_k^{'}}\cap f_k^{-[r]}(V^-_R)=\emptyset,\text{ for every }k\in\mathbb{N}.\]
\end{itemize}
\end{lemma}
\begin{proof}
(1) For each $i\in\{1,\dots, m_0\}$, the map $F_i$ is a shift-like map of type $\nu$ on $\mathbb{C}^N$, i.e.,
\[
F_i(x_1,x_2,\ldots,x_N)=(x_2,x_3,\ldots,x_N, p_i(x_{N-\nu+1})-a_ix_1),
\]
where $a_i\in\mathbb{C}^*$ and $p_i(z)=\sum\limits_{k=0}^{d_i}c_{k}z^k$, with $c_{d_i}\not=0 $ and $d_i\geq 2$. As in \cite[Section 2]{Bedford1998}, for a given $\rho\in (0,1)$, we can choose $R_0\geq 1$ sufficiently large such that for $ 1\leq i\leq m_0$ and for $|z|\geq R$,  with $R\geq R_0$, we have
\begin{equation}\label{eq0.1}
\rho |c_{d_i}z^{d_i}|<\left(|p_i(z)|\pm (1+|a_i|)|z|\right)<\rho^{-1}|c_{d_i}z^{d_i}|.
\end{equation}
We can also assume that 
\begin{equation}\label{eq0.4}
R_0>\frac{2(1+|a_i|)}{|c_{d_i}|}, \text{ for all }  i \in \{1,\ldots, m_0\}.
\end{equation}
Now, let $R\geq R_0$ and let $x=(x_1,x_2,\dots,x_N)\in V^+_R$. Then $|x_j|=\|x\|$, for some $N-\nu+1\leq j\leq N$, and hence we have  $F_i(x_1,x_2,\dots,x_N)\in V_{j-1}\cup V_N$, for $1\leq i\leq m_0$.  Thus for $N-\nu+1<j\leq N$, clearly, $F_i(x_1,x_2,\dots,x_N)\in V_R^+$.  If $j=N-\nu+1$, then by (\ref{eq0.1}) and (\ref{eq0.4}), we have $F_i(V_{N-\nu+1})\subset V_N$.  Therefore,  it follows that $f(V_R^+)\subset V_R^+$, for all $R\geq R_0$ and for all $f\in \mathcal{S}$.  

Now since each $F_i^{-1}$ is a shift map of type $(N-\nu)$, similarly as above, one can show that for $1\leq i\leq m_0$,  we have $F_i^{-1}(V_R^-)\subset V_R^{-}$, for sufficiently large $R$. Thus for  $R$ large enough, we obtain $f^{-1}(V_R^-)\subset V_R^-$, for all $f\in \mathcal{S}$. This completes the proof. 

% Then for $1\leq i\leq m_0$, we have  $F_i(x_1,x_2,\dots,x_N)\in V_{j-1}\cup V_N$. Therefore, for $N-\nu+1<j\leq N$, clearly, $F_i(x_1,x_2,\dots,x_N)\in V_R^+$. However, if $j=N-\nu+1$, then we may have $F_i(x_1,x_2,\dots, x_N)\in V_{N-\nu}$. Therefore, we choose $R_i\geq 1$ (large enough) for which equations (\ref{eq0.1}) and (\ref{eq0.4}) hold. Thus we get $F_i(x_1,x_2,\dots,x_N)\in V_N$. Take $\mathcal{R}_{\mathcal{S}}=\max\{R_1,R_2,\dots, R_{m_0}\}$. Then for $R\geq \mathcal{R}_{\mathcal{S}}$ and for $1\leq i\leq m_0$, we have $F_i(V_R^+)\subset V_R^+.$ Since each $F_i^{-1}$ is an $(N-\nu)$ shift, similarly as above one can show existence of a large $R>0$ such that $F_i^{-1}(V_R^-)\subset V_R^{-}$, for $1\leq i\leq m_0$ . This completes the proof. 

\medskip 
\noindent 
(2) From (\ref{eq0.1}) and (\ref{eq0.4}), we can deduce the following
\begin{equation}\label{eq0.3}
F_i^{\nu}(V_R^+)\subset \mathsf{int}(V_R^+) \text{ and } F_i^{-(N-\nu)}(V_R^-)\subset \mathsf{int}(V_R^-), \text{ for } 1\leq i\leq m_0.
\end{equation}
Therefore, for every $f\in \cS,$ we get
\begin{equation}\label{eq0.5}
f^{[\nu]}(V^+_R)\subset \mathsf{int}(V^+_R) \text{ and } f^{-[N-\nu]}(V^-_R)\subset \mathsf{int}(V^-_R),
\end{equation}
which proves $(2)$.

\medskip
\noindent
(3) Note that (\ref{eq0.1}) can further be rewritten as 
\begin{equation}\label{eq0.2}
\rho c_1 |z^{d_i}|<\left(|p_i(z)|\pm (1+|a_i|)|z|\right)<\rho^{-1}c_2 |z^{d_i}|,
\end{equation}
where $c_1=\min\{|c_{d_i}|: 1\leq i\leq m_0\}$ and $c_2=\max\{|c_{d_i}|:  1\leq i\leq m_0\}$.
Now we shall demonstrate the construction of the sequence $\{R_k\}$. Let $d_0=\min\{d_i: 1\leq i\leq m_0\}$ and $R\geq \mathcal{R}_{\mathcal{S}}$ be such that $1 < R< \rho c_1 R^{d_0}$.  
Since $F_i^r(V_R^+)\subset V_R^+$, for $1\leq i\leq m_0$ and for any $r\in\mathbb{N}$,  we simply take $R_1={R}/{2}$. Now for $m\in\mathbb{N}$ and $k_m=m\nu$, let
$$
f_{k_m}=g_{k_m}\circ g_{k_{m-1}}\circ\dots\circ g_{k_2}\circ g_{k_1},
$$
where for each $1\leq i\leq m$, the map $g_{k_i}$ is a composition of $\nu$ number of the members of the generating set $\mathcal{G}$. Using (\ref{eq0.2}), we have 
$$
\|g_{k_i}(x)\|>\rho c_1\|x\|^{d_0}> \rho c_1 R^{d_0}, 
$$ 
for $1\leq i \leq m$ and for $x\in V_R^+.$ Now 
\[
f_{k_m}^{[r]}=g_{k_m}^{[r]}\circ g_{k_{m-1}}^{[r]}\circ\dots\circ g_{k_2}^{[r]}\circ g_{k_1}^{[r]},
\]
for any $r\geq 1$. Since $g_{k_i}^{[r]}$, for $1\leq i \leq m$,  is composition of at least $\nu$ number of  members of the generating set, we have 
$$
\left\lVert g_{k_i}^{[r]}(x)\right\rVert>\rho c_1\|x\|^{d_0}> \rho c_1 R^{d_0},
$$
for any $x\in V_R^+.$  Therefore, inductively, for all $m\geq 1$,  we have 
$$
\left \lVert f_{k_m}^{[r]}(x)\right\rVert=\left\lVert g_{k_m}^{[r]}\circ g_{k_{m-1}}^{[r]}\circ\dots\circ g_{k_2}^{[r]}\circ g_{k_1}^{[r]}(x)\right\rVert> {\left(\rho c_1\right)}^{1+d_0+\dots+d_0^{m-1}} R^{d_0^m}.
$$
Now for  $1\leq k<\nu$, take $R_k={R}/{2}$, and for $m\geq 1$ with $m\nu\leq k< (m+1)\nu$, take $R_k=\rho c_1 R_{(m-1)\nu}^{d_0}$, where $R_{0}= R.$

\medskip 
\noindent 
Using similar arguments, we can find a sequence $\{R_k^{'}\}$ such that $R_k^{'}\to\infty$, as $k\to\infty$ and  we have
$V_{R_k^{'}}\cap f_k^{-[r]}(V_R^-)=\emptyset$ for any $k,r \in\mathbb{N}$. This completes the proof. \qedhere

\end{proof}
 
\begin{lemma}\label{lemma0.2}
The strong filled Julia sets and the weak filled Julia sets, i.e., $\mathcal{K}_{ \cS}^{\pm}$ and $\textbf{K}_{ \cS}^{\pm}$, are closed subsets of $\mathbb{C}^N$. Further,  $\mathcal{K}_{ \cS}^{\pm}\subset \textbf{K}_{ \cS}^{\pm}\subset V_{R}\cup V_R^{\mp}.$
\end{lemma}
\begin{proof}
Let $U_0=\mathsf{int}(V_R^+)$. For every $k\in\mathbb{N}$,  let $U_k$ and $\mathcal{U}_k$ be two open sets defined as follows:
\[
U_k=\bigcap\limits_{f\in \cG_k}f^{-[\nu]}(U_0) \text{ and }\mathcal{U}_k=\bigcup\limits_{f\in \cG_k}f^{-[\nu]}(U_0).
\]
Since every $f\in \cS$ is a biholomorphism, we have 
\[\overline{U_k}=\bigcap\limits_{f\in  \cG_k}f^{-[\nu]}(\overline{U_0}) \text{ and }\overline{\mathcal{U}_k}=\bigcup\limits_{f\in \cG_k}f^{-[\nu]}(\overline{U_0}).\]
First, we shall observe that for every $k\in\mathbb{N}$, we have $\overline{U_k}\subset U_{k+1} \text{ and } \overline{\mathcal{U}_k}\subset \mathcal{U}_{k+1}.$
Using (\ref{eq0.5}), we have $F_i^{\nu}(x)\in U_0$ whenever $x\in V_R^{+}=\overline{U}_0$ and $1\leq i\leq m_0$. This implies that $\overline{U_0}\subset F_i^{-\nu}(U_0)$, for $1\leq i\leq m_0.$ Therefore, $\overline{U_0}\subset U_1\subset \mathcal{U}_1.$ Also, for every $f\in \cS$ such that $ f\in \cG_k$, we have $f^{-[\nu]}(\overline{U_0})\subset f^{-[\nu]}\circ F_i^{-\nu}(U_0)$, for  $1\leq i\leq m_0$. Therefore, we get 
\[
\overline{U_k}=\bigcap_{f\in\mathcal{G}_k}f^{-[\nu]}(\overline{U_0})\subset \bigcap_{f\in\mathcal{G}_k}\bigcap_{i=1}^{m_0} f^{-[\nu]}\circ F_i^{\nu}(U_0)=\bigcap_{f\in \mathcal{G}_{k+1}}f^{-[\nu]}(U_0)=U_{k+1}, \text{ and}
\]
\[
\overline{\mathcal{U}_k}=\bigcup_{f\in\mathcal{G}_k}f^{-[\nu]}(\overline{U_0})\subset \bigcup_{f\in\mathcal{G}_k}\bigcap_{i=1}^{m_0} f^{-[\nu]}\circ F_i^{\nu}(U_0)=\bigcup_{f\in \mathcal{G}_{k+1}}f^{-[\nu]}(U_0)=\mathcal{U}_{k+1}.
\]

\medskip
\noindent
Now, let $U^{+}=\bigcup_{k\geq 0}U_k$  and $\mathcal{U}^{+}=\bigcup_{k\geq 0}\mathcal{U}_k.$ 
Being countable unions of open sets, both $U^{+}$ and $\mathcal{U}^{+}$ are open.
Hence, to show that $\textbf{K}_{\mathcal{S}}^+$ and $\mathcal{K}_{\mathcal{S}}^+$ are closed sets, 
it is enough to show that 
$\textbf{U}_{ \cS}^{+}=\mathbb{C}^N\setminus \textbf{K}_{\mathcal{S}}^+=U^{+}$ and 
$\mathcal{U}_{\mathcal{S}}^+=\mathbb{C}^N\setminus \mathcal{K}_{\mathcal{S}}^+=\mathcal{U}^+.$

Let $z\in U^+$, i.e., there exists $k_0\geq 1$ such that $z\in U_{k_0} $. This implies that $f^{[\nu]}(z)\in \mathsf{int}(V_R^+)$, for every $f\in \mathcal{G}_{k_0}$. Let $\{f_n\}\subset \mathcal{S}$ be any sequence such that $f_n\in\mathcal{G}_n$. 
 For $k\geq 1$, we have $f_{k_0+k}^{[\nu]}=h_k^{[\nu]}\circ g_{k}^{[\nu]}$ 
 for some $h_k\in \mathcal{G}_{k}$ 
 and $g_{k}\in\mathcal{G}_{k_0}$, and thus
 $f_{k_0+k}^{[\nu]}(z)=h_k^{[\nu]}\circ g_{k}^{[\nu]}(z)\in h_k^{[\nu]}(\mathsf{int}(V_R^+))$.
  By Lemma \ref{lemma0.1}, there exists a  sequence $\{R_k\}$ 
  such that $R_k\to\infty$, as $k\to\infty$, and $h_k^{[\nu]}(\mathsf{int}(V_R^+))\cap V_{R_k}=\emptyset$, 
  i.e., $\lVert f_{k_0+k}^{[\nu]}(z)\rVert> R_k$. Hence, $\|f_n^{[\nu]}(z)\|\to\infty$, 
  as $n\to\infty$.  Therefore, $z\in \textbf{U}_{ \cS}^{+}$. Now, assume that there exists  $z_0\in \textbf{U}_{ \cS}^{+}\cap (\mathbb{C}^N\setminus U^+),$ i.e., there exists a sequence $\{f_k\}\subset  \cS$ such that $f_k\in\cG_{n_k}$ and $f_k^{[\nu]}(z_0)\in V_R \cup  V_R^{-}$. This implies that $z_0\in f_k^{-[\nu]}(V_R^{-})$ for large $k$, then by Lemma \ref{lemma0.1}, $z_0\not\in \cup_{k}V_{R_{n_k}^{'}}=\mathbb{C}^N$. This is a contradiction. 
  
To show that $\mathcal{U}^+=\mathcal{U}_{\mathcal{S}}^+$, first let $z\in \mathcal{U}^+$, i.e., there exists  $k_0\in\mathbb{N}$ such that $z\in \mathcal{U}_{k_0}.$ This implies that there exists $f\in\mathcal{G}_{k_0}$ such that $f^{[\nu]}(z)\in\mathsf{int}(V_R^+).$  Therefore, using (\ref{eq0.2}), we get $\|f^{[n\nu]}(z)\|\to\infty$,  as $n\to\infty.$ Therefore, $z\in\mathcal{U}_{\mathcal{S}}^+.$ Now suppose there exists  $z_0\in \mathcal{U}_{\mathcal{S}}^+\cap (\mathbb{C}^N\setminus \mathcal{U^+}),$ i.e., there exists $f_k\in \mathcal{G}_{n_k}$ such that $f_k^{[\nu]}(z_0)\in V_R^-$ for large $k\in\mathbb{N}$, then by Lemma \ref{lemma0.1}, we get $z_0\not\in \cup_k V_{R_{n_k}^{'}}=\mathbb{C}^N$. This  is  a contradiction.

By definition of $U^+$, it is clear that $V_R^+\subset U^+$. Therefore, $\textbf{K}_{\mathcal{S}}^+=\mathbb{C}^N\setminus U^+\subset V_R\cup V_R^-.$ Also, $\mathcal{K}_{\mathcal{S}}^+\subset \textbf{K}_{\mathcal{S}}^+$ follows by definition. 
\end{proof}

\begin{lemma}\label{lemma0.3}
Let $B$ be any compact subset of $\mathbb{C}^N.$ Then for any $R> R_{\mathcal{S}}$, there exists $k_{B}\in \mathbb{N}$ such that 
\[
f^{[\nu]}(B)\subset V_R\cup \mathsf{int}(V_R^{+}) \text{ and }
f^{-[N-\nu]}(B)\subset V_R\cup \mathsf{int}(V_R^{-}),\] 
for every $ f\in\cG_k$ and  for every $k\geq k_{B}.$
\end{lemma}
\begin{proof}
Suppose that there does not exist any $k_B\in\mathbb{N}$ such that the first inclusion holds. Then, for every $k\in\mathbb{N}$, there exists an $f_k\in \cG_{k_n}$ and $z_{k}\in B$ such that $f_k^{[\nu]}(z_{k})\in V_R^{-}$. Therefore, by Lemma \ref{lemma0.1}, we get $z_k\in V_{R_{k_n}}^-$. Since $R_{k_n}\to\infty$, as $n\to\infty$, we have $\|z_k\|\to\infty$. This is a contradiction as $z_k\in B$ for every $k\geq 1$ and $B$ is compact.  

\medskip 
\noindent 
A similar argument can be employed to obtain the latter inclusion. Clearly, we can take a common $k_B$ satisfying both the inclusions. 
\end{proof}

\begin{lemma}\label{lemma1.1}
Let $B^+$ be a  compact subset of $\textbf{U}_{ \cS}^+$ and $B^-$ be a compact subset of $\textbf{U}_{ \cS}^-$. Then for any $R\geq R_{ \cS}$, there exists a  $K\in\mathbb{N}$ such that
\[
f^{[\nu]}(B^+)\subset V_R^+ \text{ and } f^{-[N-\nu]}(B^-)\subset V_R^-,
\]
for every $ f\in\cG_k$ and for every  $k\geq K.$
\end{lemma}
\begin{proof}
By Lemma \ref{lemma0.2}, $\textbf{U}_{\cS}^+=\bigcup\limits_{k\geq 0}U_k$, where $U_k= \bigcap\limits_{f\in \cG_k} f^{-[\nu]}(\mathsf{int}(V_R^+))$, for every $k\geq 1$ with $\overline{U_k}\subseteq U_{k+1}$. Since  $B^+$ is a compact subset of $\textbf{U}_{\cS}^+$, there exists a $K\in\mathbb{N}$ such that 
\[B^+\subset \bigcap\limits_{f\in \cG_k} f^{-[\nu]}(V_R^+), \text{ for every } k\geq K. \]
Taking forward image on both sides of the above inclusion under $f^{[\nu]}$, we get the first inclusion.

\medskip
\noindent
For the second inclusion, we can apply the same arguments as above. A natural number $K$ can be chosen so that both the inclusions are satisfied.
\end{proof}

\section{Existence of Green's functions: Proof of Theorem \ref{main theorem}}

\noindent 
For $k\geq 1$, we define 
\[
G_k^{+}(x)=\frac{1}{D^k}\sum\limits_{f\in \cG_k}\log^{+}\|f^{[\nu]}(x)\|,
\]
and 
\[
G_k^{-}(x)=\frac{1}{D^k}\sum\limits_{f\in \cG_k}\log^{+}\|f^{-[N-\nu]}(x)\|,
\]
where $\log^+(t)=\max\{\log t,0\}$, for $t\in \mathbb{R}$. 

\begin{theorem}\label{thm3.1}
Let $\mathcal{S}$ be a finitely generated semigroup as considered in the Introduction. Then, the sequences $\{G_k^{\pm}\}$ converge pointwise to plurisubharmonic continuous functions $G_\mathcal{S}^\pm$, respectively, on  $\mathbb{C}^N$.
% where  \\
%\[G_k^{+}(x)=\frac{1}{D^k}\sum\limits_{f\in \cG_k}\log^{+}\|f^{[\nu]}(x)\| \text{ and }G_k^{-}(x)=\frac{1}{D^k}\sum\limits_{f\in \cG_k}\log^{+}\|f^{-[N-\nu]}(x)\|,\]
%for $k\in\mathbb{N}$ and $x\in\mathbb{C}^N$.
\end{theorem}
\begin{proof}
We shall only demonstrate a proof of pointwise convergence of the sequence $\{G_k^+\}$ to a plurisubharmonic continuous function $G_\mathcal{S}^+$ on $\mathbb{C}^N$. For the convergence of $\{G_k^-\}$, one can use similar arguments. We shall divide our proof into the following steps.
\begin{enumerate}
\item The sequence $\{G_k^+\}$ converges pointwise on $\mathbb{C}^N$.
\item The limit function is a non-constant plurisubharmonic continuous function.
\end{enumerate} 
To prove $(1)$, it is enough to show that the sequence $\{G_k^+\}$ converges pointwise on $\textbf{U}_{\mathcal{S}}^+$ and $\textbf{K}_{\mathcal{S}}^+.$  First  we prove that the sequence $\{G_k^+\}$ converges uniformly on compact subsets of $\textbf{U}_{\mathcal{S}}^+$.  Let 
 $B^+$ be a compact subset of $\textbf{U}_ \cS^+$, then by Lemma \ref{lemma1.1}, there exists $k_{B^+}\in \mathbb{N}$ such that $f^{[\nu]}(B^+)\subset V_R^+$, for every $f\in \cG_k$ and $k\geq k_{B^+}.$ A direct calculation  gives us that 
\[G^+_k(x)=\frac{1}{D^{k_{B^+}}}\sum\limits_{f\in \cG_{k_{B^+}}}G^+_{k-{k_{B^+}}}\left(f^{[\nu]}(x)\right),\]
for any $x\in B^+$ and  $k>k_{B^+}.$  Now, if $\{G_k^+\}$ converges uniformly on $V_R^+$, then we get that 
 $\left\{G^+_{k-k_{B^+}}\right\}$ is uniformly  convergent on  $f^{[\nu]}(B^+)$, for every $f\in \mathcal{G}_{k_{B^+}}$, which further implies that $\{G^+_k\}$ converges uniformly on $B^+\subset \textbf{U}^+_{ \cS}$. In addition, as each $G_k^+$ is plurisubharmonic and the convergence is uniform, we get that the limit function $G_{\mathcal{S}}^+$, is also plurisubharmonic on $\textbf{U}^+_{ \cS}$. Now, to complete the above argument, we prove
 that $\{G_k^+\}$ converges uniformly on $V_R^+$.  To show this it is sufficient to prove  that 
  the series $\sum_{k=0}^{\infty}(G_{k+1}^{+}-G_{k}^{+})$ converges uniformly on $V^{+}_R$. First, observe that for $x\in V_R^+$, 
\begin{align*}
G_{k+1}^{+}(x)-G_{k}^{+}(x)&=\frac{1}{D^{k+1}}\sum\limits_{f\in \cG_{k+1}}\log^{+}\left\|f^{[\nu]}(x)\right\| -\frac{1}{D^k}\sum\limits_{f\in \cG_k}\log^{+}\left\|f^{[\nu]}(x)\right\| \\
&=\frac{1}{D^{k+1}}\sum\limits_{i=1}^{m_0}\sum\limits_{h\in \cG_k}\log^{+}\left\|F_i^{[\nu]}\circ h^{[\nu]}(x)\right\| -\frac{1}{D^k}\sum\limits_{ f\in \cG_k}\log^{+}\left\|f^{[\nu]}(x)\right\|. 
\end{align*}
Now, for every $f\in \cS \cap \cG_k$, we write $f^{[\nu]}(x)=z^f=(z_1^f,z_2^f,\dots,z_N^f)$ and $F_i^{[\nu]}(z^f)=y_i^f=(y_{i,1}^f,y_{i,2}^f,\dots,y_{i,N}^f)$, for $1\leq i\leq m_0.$ This gives  
\[G_{k+1}^{+}(x)-G_{k}^{+}(x)=\frac{1}{D^{k+1}}\sum\limits_{i=1}^{m_0}\sum\limits_{f\in \cG_k}\log^{+}\left\|y_i^f\right\| -\frac{1}{D^k}\sum\limits_{f \in \cG_k}\log^{+}\left\|z^f\right\|.\]
Further, for every  $f\in \cS \cap \cG_k$, let $N-\nu+1\leq r^f,s^f\leq N$ be such that $\left\lVert z^f\right\rVert=\left \lvert z_{r^f}^f\right \rvert$ and $\left\lVert y_i^f\right\rVert=\left \lvert y_{i, s^f}^f\right \rvert$, for every $1\leq i\leq m_0.$ Then
\begin{align*}
G_{k+1}^{+}(x)-G_{k}^{+}(x)&=\frac{1}{D^{k+1}}\sum\limits_{i=1}^{m_0}\sum\limits_{f\in \cG_k}\log^{+}\left|y_{i, s^f}^f\right| -\frac{1}{D^k}\sum\limits_{f\in \cG_k}\log^{+}\left|z_{r^f}^f\right|\\
&=\frac{1}{D^{k+1}}\left(\sum\limits_{i=1}^{m_0}\sum\limits_{f\in \cG_k}\log^{+}\left|y_{i, s^f}^f\right| -D\sum\limits_{f\in \cG_k}\log^{+}\left|z_{r^f}^f\right|\right)\\
&=\frac{1}{D^{k+1}}\left(\sum\limits_{i=1}^{m_0}\sum\limits_{f\in \cG_k}\log^{+}\left|y_{i, s^f}^f\right| -(d_1+d_2+\dots+d_{m_0})\sum\limits_{f\in \cG_k}\log^{+}\left|z_{r^f}^f\right|\right)\\
&=\frac{1}{D^{k+1}}\left(\sum\limits_{f\in \cG_k}\log^{+}\left|y_{1, s^f}^f\right|+\log^{+}\left|y_{2, s^f}^f\right|+\dots+\log^{+}\left|y_{{m_0}, s^f}^f\right|\right. \\
&\left.\,\quad-(d_1+d_2+\dots+d_{m_0})\sum\limits_{f\in \cG_k}\log^{+}\left|z_{r^f}^f\right|\right)\\
&=\frac{1}{D^{k+1}}\left(\sum\limits_{f \in \cG_k}\log^{+}\frac{\left|y_{1,s^f}^f\right|}{\left|z_{r^f}\right|^{d_1}}+\log^{+}\frac{\left|y_{2,s^f}^f\right|}{\left|z_{r^f}\right|^{d_2}}+\dots+\log^{+}\frac{\left|y_{m_0,s^f}^f\right|}{\left|z_{r^f}\right|^{d_{m_0}}}\right).
\end{align*}
Using \cite[Equation 7]{Bedford1998}, each of the above term is bounded. Therefore, we can find  $M_0>0$ such that
\begin{equation}\label{eq0.7}
|G_{k+1}^{+}(x)-G_{k}^{+}(x)|\leq \left(\frac{m_0}{D}\right)^{k+1} M_0.
\end{equation}
Since $m_0/D<1/2$, the sequence $\{G_k^+\}$ is uniformly Cauchy on $V_R^+,$ and hence it converges uniformly to a plurisubharmonic function on $V_R^+.$ 

\medskip
\noindent
Consider the subset $\textbf{K}_{\mathcal{S}}^+$. Note that for every $x\in\mathcal{K}_{\mathcal{S}}^+\subset \textbf{K}_{\mathcal{S}}^+$, the sequence $\{G_k^+(x)\}$ converges to zero. Now, we show that the sequence $\{G_k^+\}$ converges pointwise on $\textbf{K}_{\mathcal{S}}^+\setminus \mathcal{K}_{\mathcal{S}}^+$. 
Let us first define the following sets
for each $x\in\mathbb{C}^N$.
\begin{align*}
 \cS^b(x)&=\{f\in \cS: f^{[\nu]}(x)\in V_R\cup V_R^-\},  \\
 \cS^u(x)&=\{f\in \cS: f^{[\nu]}(x)\in \mathsf{int}(V_R^+)\}.  
\end{align*}
For $k\geq 1,$ let $\cG^b_k(x)= \cS^b(x)\cap \cG_k$ and $\cG^u_k(x)= \cS^u(x)\cap \cG_k.$
Now, by $(\ref{eq0.3})$, we can deduce that 
\[\# \cG_{k+1}^b(x)\leq m_0(\# \cG_k^b(x)) \text{ and }m_0(\# \cG_k^u(x))\leq \# \cG_{k+1}^u(x).\]
Following the above notation, for every $k\geq 1,$ we can further define the following sequences as
\[G_k^b(x)=\sum\limits_{f\in \cG_k^b(x)}\frac{\log^+\left\|f^{[\nu]}(x)\right\|}{D^k} \text{ and }G_k^u(x)=\sum\limits_{f\in \cG_k^u(x)}\frac{\log^+\left\|f^{[\nu]}(x)\right\|}{D^k},\]
for every $x\in\mathbb{C}^N$.
Note that $G_k^+(x)=G_k^b(x)+G_k^u(x)$,  for every $x\in\mathbb{C}^N$ and $k\geq 1.$ Now, for the convergence of the sequence $\{G_k^+\}$ on $\textbf{K}_{\mathcal{S}}^+\setminus\mathcal{K}_\mathcal{S}^+$, we first check the convergence of both the sequences $\{G_k^b\}$ and $\{G_k^u\}$.

\medskip
\noindent
\textit{Convergence of the sequence $\{G_k^b\}$}: We prove a stronger claim, namely, the sequence $\{G_k^b\}$ converges uniformly to zero on every compact subset of $\mathbb{C}^N.$ In particular, $\{G_k^b\}$ converges pointwise to zero on $\textbf{K}_{\mathcal{S}}^+\setminus\mathcal{K}_{\mathcal{S}}^+.$ 
Let $B$ be any compact subset of $\mathbb{C}^N.$ Then, by Lemma \ref{lemma0.3}, there exists $k_{B}\in\mathbb{N}$ such that $f^{[\nu]}(B)\subset V_R\cup \mathsf{int}(V_R^+)$, for every $f\in \cG_k$ and for all $k\geq k_{B}.$ Consequently, for every $x\in B$, $k\geq k_B$ and  $f\in  \cG_k^b(x)$, we have $f^{[\nu]}(B)\subset \overline{V_R}$, i.e.,
\[\sup\left\{\left\|f^{[\nu]}(x)\right\|: x\in B \text{ and }f\in \cG_k^b(x)\right\}\leq R.\]
Thus for every $x\in B$, we have 
\[
G_k^b(x)=\sum\limits_{f\in \cG_k^b(x)}\frac{\log^+\left\|f^{[\nu]}(x)\right\|}{D^k} \leq \left(\frac{m_0}{D}\right)^k\log R<\left(\frac{1}{2}\right)^k\log R\to 0 \text{ as }k\to\infty.
\]
Therefore, $\{G_k^b\}$ converges uniformly on $B$.

\medskip
\noindent
\textit{Convergence of the sequence $\{G_k^u\}$}: We first observe that for every $x_0\in \textbf{K}_{ \cS}^{+} \setminus \mathcal{K}_{ \cS}^+$, there exist a constant $M_2>1$ and a positive integer $l_{x_0}$ such that for every $k\geq l_{x_0}$, we have 
\begin{equation}\label{eq3.01}
G_k^u(x_0)-M_2\left(\frac{m_0}{D}\right)^{k+1}\leq G_{k+1}^u(x_0)\leq G_k^u(x_0)+ M_2\left(\frac{m_0}{D}\right)^{k+1}.
\end{equation}
Since $\sum_{i=0}^{\infty}(m_0/D)^i$ converges, we can conclude that the sequence $\{G_k^u(x_0)\}$ converges.
As $x_0\in \textbf{K}_{ \cS}^{+} \setminus \mathcal{K}_{ \cS}^+$, there exists a sequence $\{f_n\}\subset  \cS$ such that $\left\|f_n^{[\nu]}(x_0)\right\|\to\infty$,
as $n\to\infty.$ In particular, there exist positive integers $k_{x_0}$ and $N_{x_0}$ such  that 
\[1\leq \#  \cG_{k_{x_0}}^u(x_0)=N_{x_0}<m_0^{k_{x_0}}.\]
By $(\ref{eq0.3})$, for every $1\leq i\leq m_0$, we get $F_i^{\nu}\circ f^{[\nu]}(x_0)\in V_R^+$ whenever $f\in  \cG_{k_{x_0}}^u(x_0).$ Hence, for every $k\geq k_{x_0}$, we have 
\[m_0^{k-k_{x_0}}N_{x_0}\leq \#  \cG_{k}^u(x_0)<m_0^{k_{x_0}}.\]
Observe that for $x\in V_R^+$ and for every $1\leq i\leq m_0$, we have $\left\|F_i^{\nu}(x)\right\|=\max\{|\pi_j\circ F_i^{\nu}(x)|: N-\nu+1\leq j\leq N\}.$ Also by (\ref{eq0.2}), for every $1\leq i\leq m_0$, we get
\begin{equation}\label{eq3.1}
m \|x\|^{d_i}<\left\|F_i^{[\nu]}(x)\right\|< M  \|x\|^{d_i},
\end{equation}
where $m=\rho c_1\in (0,1)$ and $M=\rho c_2>1.$ Further,  taking $\log^+$ on both sides, we obtain 
\begin{equation}\label{eq3.2}
\log m +d_i \log ^+\|x\|<\log^+\left\|F_i^{[\nu]}(x)\right\|< \log M+d_i\log^+ \|x\|.
\end{equation}
Now, for every $k\geq k_{x_0}$,
\begin{align*}
G_{k+1}^u(x_0)&=\sum\limits_{f\in \cG_{k+1}^u(x_0)}\frac{\log^+\left\|f^{[\nu]}(x_0)\right\|}{D^{k+1}}\\
&\geq \frac{1}{D^{k+1}}\sum\limits_{i=1}^{m_0}\sum\limits_{h\in \cG_{k}^u(x_0)}\log^+\left\|F_i^{\nu}\circ h^{[\nu]}(x_0)\right\|\\
&\geq \sum\limits_{i=1}^{m_0}\sum\limits_{h\in \cG_{k}^u(x_0)} \frac{d_i\log^+\left\|h^{[\nu]}(x_0)\right\|+\log m}{D^{k+1}}
\hskip0.35\textwidth\text{ (by (\ref{eq3.2}))}\\
&=\sum\limits_{h\in \cG_{k}^u(x_0)}\frac{(\sum_{i=1}^{m_0} d_i)}{D}\frac{\log^+\left\|h^{[\nu]}(x_0)\right\|}{ D^{k}}+\sum\limits_{i=1}^{m_0}\sum\limits_{f\in \cG_{k}^u(x_0)} \frac{\log m}{D^{k+1}}\\
&=G_{k}^u(x_0)+\frac{m_0(\#\cG_{k}^u(x_0))}{D^{k+1}}\log m\\
&\geq G_{k}^u(x_0)- m_1\left(\frac{m_0}{D}\right)^{k+1}, 
\end{align*}
where $m_1=-\log m>0$ as $m\in (0,1)$.
Also, by Lemma \ref{lemma0.3}, there exists a positive integer $k_{x_0}^{'}$ such that for $k\geq k_{x_0}^{'}$ and $f\in\mathcal{G}_k$, we have $f^{[\nu]}(x_0)\in V_R\cup \mathsf{int}(V_R^+)$. In particular, for $f\in \mathcal{G}_k^b(x_0)$, we have $f^{[\nu]}(x_0)\in V_R$, i.e., $\left\|f^{[\nu]}(x_0)\right\|\leq R$. Now, let $l_{x_0}\geq \max\{k_{x_0}, k_{x_0}^{'}\}$ and $M_1=\max\{\left\|F_i^{\nu}(x)\right\|: x\in\overline{V_R}, 1\leq i\leq m_0\}.$ Further, for every $k, l\geq 1,$ we introduce the following subsets.
\[ \cG_{k,l}^u(x_0)=\{f_1\circ f_2: f_1\in  \cG_l \text{ and }f_2\in \cG_k^u(x_0)\}.\]
Using Lemma \ref{lemma0.1}, we get $ \cG_{k,l}^u(x_0)\subset  \cG_{k+l}^u(x_0)$ and $\# \cG_{k,l}^u(x_0)=m_0^l(\#  \cG_k^u(x_0))$, for $k\geq l_{x_0}.$ Let $f\in  \cG_{k+1}^u(x_0)\setminus  \cG_{k,1}^u(x_0)$. This means that $f=F_i\circ \widetilde{f}$ for some $\widetilde{f}\in  \cG_{k}^b(x_0)$ and $1\leq i\leq m_0.$ Also, $\left\|f^{[\nu]}(x_0)\right\|\leq M_1$ and $\#( \cG_{k+1}^u(x_0)\setminus  \cG_{k,1}^u(x_0))=\# \cG_{k+1}^u(x_0)-\# \cG_{k,1}^u(x_0)\leq m_0^{k+1}-m_0(\# \cG_k^u(x_0)).$
Therefore,
\begin{align*}
G_{k+1}^u(x_0)&=\sum\limits_{f\in \cG_{k+1}^u(x_0)}\frac{\log^+\left\|f^{[\nu]}(x_0)\right\|}{D^{k+1}}\\
&=\sum\limits_{f\in \cG_{k, 1}^u(x_0)}\frac{\log^+\left\|f^{[\nu]}(x_0)\right\|}{D^{k+1}}+\sum\limits_{f\in \cG_{k+1}^u(x_0)\setminus  \cG_{k, 1}^u(x_0)}\frac{\log^+\left\|f^{[\nu]}(x_0)\right\|}{D^{k+1}}.
\end{align*}
Simplifying the above two sums separately, we get
\begin{align*}
\sum\limits_{f\in \cG_{k, 1}^u(x_0)}\frac{\log^+\left\|f^{[\nu]}(x_0)\right\|}{D^{k+1}}
&=\sum\limits_{i=1}^{m_0}\sum\limits_{h\in \cG_{k}^u(x_0)}\frac{\log^+\left\|F_i^{\nu}\circ h^{[\nu]}(x_0)\right\|}{D^{k+1}}\\
&\leq \sum\limits_{i=1}^{m_0}\sum\limits_{h\in \cG_{k}^u(x_0)}\frac{d_i\log^+\left\|h^{[\nu]}(x_0)\right\|+\log M}{D^{k+1}}\hskip0.2\textwidth\text{(by }(\ref{eq3.2}))\\
&=\sum\limits_{h\in \cG_{k}^u(x_0)}\frac{(\sum_{i=1}^{m_0}d_i)\log^+\left\|h^{[\nu]}(x_0)\right\|}{D^{k+1}}+ \sum\limits_{i=1}^{m_0}\sum\limits_{h\in \cG_{k}^u(x_0)}\frac{\log M}{D^{k+1}}\\
&= G_k^u(x_0) +\frac{m_0\#( \cG_k^u(x_0))\log M}{D^{k+1}}\\
&\leq G_k^u(x_0)+\left(\frac{m_0}{D}\right)^{k+1}\log M,
\end{align*}
and
\begin{align*}
\sum\limits_{f\in \cG_{k+1}^u(x_0)\setminus  \cG_{k, 1}^u(x_0)}\frac{\log^+\left\|f^{[\nu]}(x_0)\right\|}{D^{k+1}}&\leq \frac{\#( \cG_{k+1}^u(x_0)\setminus  \cG_{k, 1}^u(x_0))}{D^{k+1}}\log^+ M_1\\
&\leq \left(\frac{m_0}{D}\right)^{k+1}\log^+ M_1.
\end{align*}
Therefore, on  choosing $M_2=\max\{ m_1, \log M+\log^+ M_1\},$ we get our desired claim. 

\medskip
\noindent
The convergence of both of the above sequences, $\{G_k^b\}$ and $\{G_k^u\}$, gives us the convergence of $\{G_k^+\}$ on $\textbf{K}_{\mathcal{S}}^+\setminus \mathcal{K}_{\mathcal{S}}^+.$ With this, the proof of $(1)$ is complete.

\medskip
\noindent
$(2)$ In the proof of $(1)$, we observed that the limit function, $G_{\mathcal{S}}^+$ is identically zero on $\mathcal{K}_{\mathcal{S}}^+,$ and hence $G_{\mathcal{S}}^+$ is continuous plurisubharmonic on $\mathsf{int}(\mathcal{K}_{\mathcal{S}}^+)$. So, we need to show that  $G_{\mathcal{S}}^+$ is a non-constant plurisubharmonic continuous on $\mathcal{U}_{\mathcal{S}}^+$ and $\partial\mathcal{U}_{\mathcal{S}}^+=\partial \mathcal{K}_{\mathcal{S}}^+$. We first show that $G_{\mathcal{S}}^+$ is a plurisubharmonic continuous function on  $\mathcal{U}_{\mathcal{S}}^+$. 

\medskip
\noindent
Let $B^+$ be any compact subset of $\mathcal{U}_{ \cS}^+$. Then, for every $x\in B^+$, there exist positive integers $k_x, N_x$ such that 
\[1\leq \# \cG_{k_x}^u(x)=N_x\leq m_0^{k_x}.\]
Since for every $f\in  \cG_{k_x}^u(x)$, $f^{[\nu]}$ 
is continuous and $\mathsf{int}(V_R^+)$ is open, 
there exists  $\delta_x>0$ such that $\overline{B(x,\delta_x)}\subset \mathcal{U}_{ \cS}^+$ 
and $f^{[\nu]}(B(x,\delta_x))\subset \mathsf{int}(V_R^+)$.  This 
implies that for any $\zeta\in B(x,\delta_x)$, 
we have $ \cG_{k_x}^u(x)\subseteq  \cG_{k_x}^u(\zeta)$, 
and hence $N_x\leq \# \cG_{k_x}^u(\zeta)\leq m_0^{k_x}.$ 
Now, by Lemma \ref{lemma0.3}, there exists a positive integer $k_x^{'}$ 
such that for every $\zeta\in \overline{B(x,\delta_x)}$, 
we have $f^{[\nu]}(\zeta)\in V_R$, whenever $f\in \cG_k^b(\zeta)$ and $k\geq k_x^{'}$. 
Note that by applying the similar arguments which we used to prove $(\ref{eq3.01})$, we have 
\begin{equation}\label{eq3.5}
G_k^u(\zeta)-M_2\left(\frac{m_0}{D}\right)^{k+1}\leq G_{k+1}^u(\zeta)\leq G_k^u(\zeta)+M_2\left(\frac{m_0}{D}\right)^{k+1},
\end{equation}
for every $k\geq \max\{k_x,k_x^{'}\},$ i.e., 
\[\left|G_{k+1}^u(\zeta)-G_k^u(\zeta)\right|\leq M_2\left(\frac{m_0}{D}\right)^{k+1}< M_2\left(\frac{1}{2}\right)^{k+1}.\]
Therefore, the sequence $\{G_k^u\}$ is Cauchy on $\overline{B(x,\delta_x)}$.
For a given $\epsilon>0$, choose a positive integer  $l_x^u\geq \max\{k_x,k_x^{'}\}$  such that $M_2/2^{l_x^u}<\epsilon/2$. Now for every $\zeta\in\overline{B(x,\delta_x)}$ and for any  $p,q\geq l_x^u$, we have 
\[\left|G_p^u(\zeta)-G_q^u(\zeta)\right|\leq \left(\frac{1}{2}\right)^{l_x^u}M_2<\frac{\epsilon}{2}.\]
Since $B^+$ is a compact subset of $\mathcal{U}_{\mathcal{S}}^+$, there exists $k_{B^+}\in\mathbb{N}$ such that $B^+\subseteq \bigcup_{i=1}^{k_{B^+}}B(x_i,\delta_{x_i}).$ Let $\widetilde{B}^+=\bigcup_{i=1}^{k_{B^+}} \overline{B(x_i, \delta_{x_i})}.$ Recall that $\{G_k^b\}$ converges to zero on compact subsets of $\mathbb{C}^N$. Therefore,  there exists $l_{B^+}\in\mathbb{N}$ such that for every $\zeta\in B^+$ and for any $p,q\geq l_{B^+}$
\[\left|G_p^b(\zeta)-G_q^b(\zeta)\right|\leq \left|G_p^b(\zeta)\right|+\left|G_q^b(\zeta)\right|<\left(\frac{1}{2}\right)^{l_{B^+}-1}\log R<\frac{\epsilon}{2}.\]
In fact, we can assume that the above obtained $l_{B^+}$ also satisfies $l_{B^+}\geq \max\{l_{x_1}^u, l_{x_2}^u,\dots,l_{x_{k_{B^+}}}^u\}$.
This implies that for every $\zeta\in B^+$ and for any $p, q\geq l_{B^+}$, we have 
\[\left|G_p^+(\zeta)-G_q^+(\zeta)\right|<\epsilon.\]
This gives us that $\{G_k^+\}$ is uniformly Cauchy on the compact subset $B^+.$ Since $B^+$ is arbitrary, we can conclude that the sequence $\{G_k^+\}$ converges uniformly on compact subsets of $\mathcal{U}_{\mathcal{S}}^+$. Hence $G_{\mathcal{S}}^+$ is a plurisubharmonic continuous function on $\mathcal{U}_{\mathcal{S}}^+$ as each $G_k^+$ is so.

\medskip
\noindent
Now to complete the proof of $(2)$, it  only remains to show that $G_{\mathcal{S}}^+$ is a plurisubharmonic continuous function on $\partial\mathcal{K}_{\mathcal{S}}^+=\partial\mathcal{U}_{\mathcal{S}}^+$ and is non-constant on $\mathbb{C}^N$. 

\medskip
\noindent
To prove the continuity of $G_{\mathcal{S}}^+$ on $\partial\mathcal{K}_{\mathcal{S}}^+$, we shall follow the method of contradiction. Suppose that there exist a point $z_0\in\partial\mathcal{K_{\mathcal{S}}^+}$, a sequence $\{z_k\}$ in $ \mathcal{U}_{ \cS}^+$ and $c_0>0$  such that $z_k\to z_0$ and  $G_{ \cS}^+(z_k)>c_0$, for every $k\geq 1$. Taking $B^+$ as the compact set $\{z_k:k\in\mathbb{N}\cup\{0\}\}$, and applying  Lemma \ref{lemma0.3}, we get $k_{B^+}\in\mathbb{N}$ such that $f^{[\nu]}(z_k)\in V_R\cup\mathsf{int}(V_R^+)$, for every $f\in \mathcal{G}_n(z_k)$ and $n\geq k_{B^+}$. In particular, $f^{[\nu]}(z_k)\in V_R$, for every $f\in \mathcal{G}_{n}^b(z_k)$ and $n\geq k_{B^+}$. Therefore, for every $k\geq 1,$ we have 
\[\sup\left\{\left\|f^{[\nu]}(z_k)\right\|: f\in \cG_{n}^b(z_k)\text{ and }n\geq k_{B^+}\right\}\leq R.\] 
Choose $k_0\geq k_{B^+}$ such that
\begin{equation}\label{eq3.6}
c_0>\frac{M_2}{2^{k_0}}\sum\limits_{i=1}^{\infty}\left(\frac{m_0}{D}\right)^i.
\end{equation} 
Now we first observe that for every $k\geq 1$, the set $  \cG_{k_0}^u(z_k)$ is non-empty. For this,  
Suppose $ \cG_{k_0}^u(z_l)=\emptyset$, for some $l\in\mathbb{N}$. 
This implies that $ \cG_{k}^u(z_l)=\emptyset$, 
for every $1\leq k\leq k_0$. Since $G_{ \cS}^+(z_l)>0$, 
there exists $k_l>k_0$ 
such that $ \cG_{k_l}^u(z_l)\not=\emptyset.$ 
Let $k_l^{'}$ be the least of all such numbers, 
and hence $ \cG_{k}^u(z_l)\not=\emptyset$, for every $k\geq k_l^{'}>k_0.$ 
Now, by $(\ref{eq3.5})$, for every $k\geq k_l^{'}$, we have
\begin{align*}
G_k^u(z_l)&\leq\sum\limits_{i=k_l^{'}}^{\infty}M_2\left(\frac{m_0}{D}\right)^i\\
& =\frac{DM_2}{2^{k_0}(D-m_0)}\left(\frac{m_0}{D}\right)^{k_l^{'}}2^{k_0}\leq \frac{DM_2}{2^{k_0}(D-m_0)}\left(\frac{m_0}{D}\right)^{k_l^{'}}\left(\frac{D}{m_0}\right)^{k_0}\\
&= \frac{DM_2}{2^{k_0}(D-m_0)}\left(\frac{m_0}{D}\right)^{k_l^{'}-k_0}\leq\frac{DM_2}{2^{k_0}(D-m_0)}\left(\frac{m_0}{D}\right) \text{ (Since }k_l^{'}>k_0)\\
&=\frac{M_2}{2^{k_0}}\sum_{i=1}^{\infty}\left(\frac{m_0}{D}\right)^i\\
&<c_0\quad\text{ (by }(\ref{eq3.6})).
\end{align*}
This implies that $G_{ \cG}^+(z_l)< c_0,$ which is a contradiction to the fact that $G_{\mathcal{S}}^+(z_k)>c_0$, for every $k\in\mathbb{N}$. 

Now note that $ \cG_{k_0}^u(z_k)\subset  \cG_{k_0}$ and the set $\cG_{k_0}$ is finite. 
Therefore, there exists a subsequence $\{z_{k_n}\}$  of $\{z_k\}$
such that the sets $ \cG_{k_0}^u(z_{k_n})$ are equal, 
for every $n\geq 1$. Now for every $l\geq 1$ and $f\in  \cG_{k_0}^u(z_{k_n})$, 
define $f_l=F_1^l\circ f$. As $f^{[\nu]}(z_{k_n})\in \mathsf{int}(V_R^+)$, by Lemma \ref{lemma0.1}, we have the existence of a sequence $\{R_l\}$ such that $R_l\to\infty$ as $l\to\infty$ and  $f_l^{[\nu]}(z_{k_n})\in V_{R_{l}}^+$,  for every $l, n\geq 1.$ This means that $f_l^{[\nu]}(z_{0})\in \overline{V_{R_{l}}^+}$,  for every $l\geq 1,$ i.e.,  $z_0\not\in\partial\mathcal{K}_{ \cS}^+,$ which is a contradiction. This shows that for every sequence  $\{z_k\}$ in $\mathcal{U}_{\mathcal{S}}^+$ satisfying $z_k\to z_0\in\partial{\mathcal{U}_{\mathcal{S}}^+}$, we have $G_{\mathcal{S}}^+(z_k)\to 0.$ Thus $G_{\mathcal{S}}^+$ is continuous on $\partial{\mathcal{U}_{\mathcal{S}}^+}$ and this completes the proof that $G_{\mathcal{S}}^+$ is continuous on  $\mathbb{C}^N.$ 

\medskip
\noindent
To show the plurisubharmonicity of $G_{\mathcal{S}}^+$  on $\mathbb{C}^N$, it is enough to prove that $G_{\mathcal{S}}^+$ is plurisubharmonic on $\partial\mathcal{K}_{\mathcal{S}}^+$, as we have already observed that $G_{\mathcal{S}}^+$ is plurisubharmonic on both $\mathsf{int}(\mathcal{K}_{\mathcal{S}}^+)$ and $\mathcal{U}_{\mathcal{S}}^+$.
Firstly, the continuity of $G_{\mathcal{S}}^+$ implies that $G_\mathcal{S}^+$ is upper semicontinuous on $\partial\mathcal{K_{\mathcal{S}}^+}$. Since $G_{\mathcal{S}}^+$ is identically zero on $ \partial\mathcal{K_{\mathcal{S}}^+}$ and  is non-negative on $\mathcal{U}_{\mathcal{S}}^+$, it  satisfies the  sub-mean value property on $\partial\mathcal{K_{\mathcal{S}}^+}$. Hence $G_{\mathcal{S}}^+$ is plurisubharmonic on $\mathbb{C}^N$.

\medskip
\noindent
Note that by $(\ref{eq0.7})$, for every $x\in V_R^+$, we have 
\[
\left|G_{\mathcal{S}}^{+}(x)-\log \|x\|\right|\leq \sum_{i=0}
^{\infty}\left(\frac{m_0}{D}\right)^{i} M_0.
\]
Since the above inequality is true for all $x\in V_R^+$ and $\log \|x\|$ is unbounded on $V_R^+$, it follows that  $G_{\mathcal{S}}^+$ is a non-constant function on $\mathbb{C}^N$.
\end{proof}

\begin{comment}
\begin{remark}
The functions $G_{\mathcal{S}}^{\pm}$ satisfy the following.
\[\sum\limits_{i=1}^{m_0}G_{\mathcal{S}}^+(F_i^{\nu}(x))=D G_{\mathcal{S}}^+(x) \text{ and } \sum\limits_{i=1}^{m_0}G_{\mathcal{S}}^-(F_i^{(N-\nu)}(x))= \frac{G_{\mathcal{S}}^-(x)}{D} \text{ for every } x\in\mathbb{C}^N.\]
\end{remark}
\end{comment}
\begin{remark}
For $x\in V_R^{\pm}$, we have
\[G_{\mathcal{S}}^{\pm}(x)=\log \|x\|+ O(1).\]
\end{remark}
\begin{proof}
From $(\ref{eq0.7})$, it follows that for every $k\geq 1$ and $x\in V_R^+$
\[\sum\limits_{i=1}^{k} M_0\left(\frac{m_0}{D}\right)^i-\log \|x\|\leq G_{k}^{+}(x)\leq \log \|x\|+ \sum\limits_{i=1}^{k} M_0\left(\frac{m_0}{D}\right)^i,
\]
for some $M_0>1$. Therefore, we get that $G_{\mathcal{S}}^+(x)=\log \|x\|+ O(1)$  in $V_R^+$. An analogue of $(\ref{eq0.7})$ can be obtained for $G_k^-(x)$ whenever $x\in V_R^-,$ and the result follows.
\end{proof}

Now, we strengthen Theorem \ref{thm3.1} by proving that the convergence is  uniform on compact subsets of $\mathbb{C}^N.$
\begin{theorem}
The sequences $\{G_k^{\pm}\}$ converge uniformly to $G_{\mathcal{S}}^{\pm}$ on compact subsets of $\mathbb{C}^N.$
\end{theorem}
\begin{proof}
We only prove the claim for the sequence $\{G_k^+\}$, one can use similar arguments for $\{G_k^-\}$.
Let $B^+$ be any compact subset of $\mathbb{C}^N$. We have the following two cases to consider.

\medskip
\noindent
\textbf{Case 1:} Suppose either $B^+\subset\mathcal{K}_{\mathcal{S}}^+$ or $B^+\subset \mathcal{U}_{\mathcal{S}}^+ $. We have already seen the uniform convergence of $\{G_k^b\}$ on compact subsets of $\mathbb{C}^N$ while proving Theorem \ref{thm3.1}, and $G_k^+$ coincides with $G_k^b$ on $\mathcal{K}_{\mathcal{S}}^+$. The same proof also includes the uniform convergence of $\{G_k^+\}$ on compact subsets of $\mathcal{U}_{\mathcal{S}}^+.$

\medskip
\noindent
\textbf{Case 2:} Suppose $B^+\cap\mathcal{K}_{\mathcal{S}}^+\not=\emptyset$ and $B^+\cap\mathcal{U}_{\mathcal{S}}^+\not=\emptyset$. 
We can further assume that $B^+\cap\partial \mathcal{K}_{\mathcal{S}}^+\not=\emptyset$, otherwise the compact sets $B^+\cap \mathcal{K}_{\mathcal{S}}^+$ and $B^+\cap \mathcal{U}_{\mathcal{S}}^+$  of $\mathcal{K}_{\mathcal{S}}^+$ and $\mathcal{U}_{\mathcal{S}}^+$, respectively, can be dealt with separately as in Case 1.
 
\noindent Since $\mathcal{K}_{\mathcal{S}}^+$ is closed in $\mathbb{C}^N$, the set $B^+\cap \mathcal{K}_{\mathcal{S}}^+$ is a compact subset of $\mathcal{K}_{\mathcal{S}}^+$.
By Case 1, for a given $\epsilon>0$ there exists $k_0\in\mathbb{N}$ such that $|G_k^+(x)-G_{\mathcal{S}}^+(x)|<\epsilon$, for every $x\in B^+\cap \mathcal{K}_{\mathcal{S}}^+ $ and for $k\geq k_0$. 
Now for  $k\in\mathbb{N}$, define $B_k^+=B^+\cap (\mathcal{U}_k\setminus \mathcal{U}_{k-1})$, where $\mathcal{U}_k=\bigcup_{f\in\mathcal{G}_k}f^{-[\nu]}(\mathsf{int}(V_R^+))$ as defined in Lemma \ref{lemma0.2}.
Since $B^+\cap\mathcal{U}_{\mathcal{S}}^+\not=\emptyset$ and $\overline{\mathcal{U}_k}\subset \mathcal{U}_{k+1}$, for every $k\in\mathbb{N}$, there exists $k_1\in\mathbb{N}$ such that $B_k^+\not=\emptyset$, for $k\geq k_1$.
Therefore, if $k>\max\{k_0, k_1\}$ is such that $x\in B_k^+$, then $f^{[\nu]}(x)\in V_R\cup V_R^-$, whenever $f\in \mathcal{G}_m $ with $1\leq m\leq k-1.$
  In particular, by Lemma \ref{lemma0.3}, for every $x\in B_k^+$ and $f\in\mathcal{G}_{k-1}$, we have $f^{[\nu]}(x)\in V_R.$
 Recall from the proof of Theorem \ref{thm3.1} that  $M_1=\sup\{\left\|F_i^{\nu}(x)\right\|: x\in \overline{ V_R}, 1\leq i\leq m_0\}.$ 
Therefore, whenever $h\in\mathcal{G}_k$, we get $\|h^{[\nu]}(x)\|<M_1$, for every $x\in B_k^+$ with $k>\max\{k_0, k_1\}$. 
Now, let $l>k$ and $x\in B_k^+$. As in $(\ref{eq3.5})$, we get
\[G_l^+(x)=\frac{1}{D^k}\sum\limits_{f\in \mathcal{G}_k}G^+_{l-k}\left(f^{[\nu]}(x)\right)\leq \left(\frac{m_0}{D}\right)^k(\log^+ M_1+\log M)\leq \frac{M_2}{2^{k-1}},\]
where $M_2=\max\{ m_1, \log M+\log^+ M_1\}$ as chosen in the proof of Theorem \ref{thm3.1}.
Further, using the continuity of $G^+_{\mathcal{S}}$, there exists a neighbourhood $W$ of $B^+\cap \partial \mathcal{K}_{\mathcal{S}}^+$ such that $|G^+_{\mathcal{S}}(x)|<\epsilon/2$, for every $x\in W.$ 
Now, choose $k_2\geq \max\{k_0, k_1\}$ such that 
\[\widetilde{B}_{k_2}^+=\bigcup\limits_{k=k_2}^{\infty}B_k^+\subset W.\]
Also, this $k_2$ can be chosen large enough so that $M_2/2^{k_2-1}<\epsilon/4.$ This implies that for every $x\in \widetilde{B}_{k_2}^+$, if $k\geq k_2$, then 
 \[\left|G_k^+(x)-G_{\mathcal{S}}^+(x)\right|\leq \left|G_k^+(x)\right|+\left|G_{\mathcal{S}}^+(x)\right|<\frac{M_2}{2^{k_2-1}}+\frac{\epsilon}{2}<\epsilon.\]
  Now, observe that $(B^+\cap \mathcal{U}_{\mathcal{S}}^+)\setminus \widetilde{B}_{k_2}^+\subset B^+\cap \overline{\mathcal{U}_{k_2-1}}$, 
  and $B^+\cap \overline{\mathcal{U}_{k_2-1}}$ is a compact subset of $\mathcal{U}_{\mathcal{S}}^+$. 
  Hence by Case 1,  we get $k_3\in\mathbb{N}$ such that $\left|G_k^+(x)-G_{\mathcal{S}}^+(x)\right|<\epsilon/2$, for every $x\in B^+\cap \overline{\mathcal{U}_{k_2-1}}$ and for $k\geq k_3$. Altogether, we get $\left|G_k^+-G_{\mathcal{S}}^+\right|<\epsilon$ on $B^+$ for  $k\geq \max\{k_0, k_2, k_3\}.$
\end{proof}

\end{document}